\documentclass[11pt,reqno]{amsart}
\usepackage[T1]{fontenc}
\usepackage{lmodern,amssymb,amsmath,microtype}
\usepackage[letterpaper,margin=1in]{geometry}
\usepackage[hidelinks]{hyperref}
\hypersetup{pdfauthor={Yuang Yang},pdftitle={Three-colour Ramsey numbers for even cycles versus a clique}}

\usepackage{needspace}
\AddToHook{env/itemize/begin}{\postdisplaypenalty=10000}

\AddToHook{env/lemma/before}{\Needspace{9\baselineskip}}
\AddToHook{env/proposition/before}{\Needspace{16\baselineskip}}
\makeatletter
\g@addto@macro\@adjustvertspacing{%
  \abovedisplayskip=4.55pt plus 3pt minus 2pt
  \belowdisplayskip=4.55pt plus 3pt minus 2pt
  \abovedisplayshortskip=0pt plus 2pt
  \belowdisplayshortskip=2.275pt plus 2pt minus 2pt}
\renewcommand{\@settitle}{%
  \begin{center}\normalfont\LARGE\bfseries\@title\end{center}}
\g@addto@macro\@maketitle{\removelastskip}
\renewcommand{\@secnumfont}{\bfseries}
\renewcommand{\section}{%
  \Needspace{8\baselineskip}%
  \@startsection{section}{1}{\z@}%
  {-16pt plus -3pt minus -2pt}{6pt plus 2pt minus 1pt}%
  {\normalfont\Large\bfseries\raggedright}}
\renewcommand{\subsection}{%
  \Needspace{6\baselineskip}%
  \@startsection{subsection}{2}{\z@}%
  {-6pt plus -3pt minus -2pt}{-.5em}%
  {\normalfont\normalsize\bfseries}}
\makeatother

\newtheorem{theorem}{Theorem}[section]
\newtheorem{proposition}[theorem]{Proposition}
\newtheorem{lemma}[theorem]{Lemma}
\newtheorem*{claim}{Claim}
\newcommand{\E}{\mathbb E}
\newcommand{\Prb}{\mathbb P}
\newcommand{\one}{\mathbf 1}
\DeclareMathOperator{\tr}{tr}
\title[Ramsey numbers for even cycles]{Three-colour Ramsey numbers for\\ even cycles versus a clique}
\author{Yuang Yang}
\address{School of Mathematical Sciences, University of Science and Technology of China, \newline\hspace*{\parindent}Hefei 230026, China}
\email{\href{mailto:Yangya2023@mail.ustc.edu.cn}{Yangya2023@mail.ustc.edu.cn}}
\date{}
\begin{document}
\begin{abstract}
    For $\ell\in\{2,3,5\}$, we prove that the three-colour Ramsey number $r(C_{2\ell},C_{2\ell},K_m)$ has order $(m/\log m)^{\ell/(\ell-1)}$.
    The lower bound follows by counting independent sets in polarity graphs and applying the random relabelling argument of Alon and R\"odl.
    More generally, fix $0<\varepsilon,\beta<1/2$ and $c\ge1$.
    Let $n$ be sufficiently large, let $n^\varepsilon\le q\le\sqrt n$, and let $G$ be an $n$-vertex graph whose adjacency matrix $A$ satisfies $\|A-(q/n)J\|\le c\sqrt q$.
    Then, with a suitable constant $K=K(\varepsilon,c,\beta)$ and $m=\lceil K(n/q)\log q\rceil$, the number of independent $m$-sets in $G$ is at most $(\log q)^{-\beta m}\sqrt{\binom nm}$.
\end{abstract}
\maketitle
\raggedbottom

\section{Introduction}

For a graph $H$ and integers $k,m\ge2$, let $r_k(H;K_m)$ be the least $n$ such that every $(k+1)$-colouring of the edges of $K_n$ contains a monochromatic copy of $H$ in one of the first $k$ colours or a $K_m$ in the last.
Thus $r_2(H;K_m)=r(H,H,K_m)$.

The study of cycle--clique Ramsey numbers goes back to Bondy and Erd\H{o}s~\cite{BE}, who proved that $r(C_j,K_m)\le jm^2$.
Erd\H{o}s, Faudree, Rousseau and Schelp~\cite[Section~7]{EFRS} singled out the case of fixed $j$ and growing $m$ as particularly difficult.
For the shortest even cycle, Erd\H{o}s~\cite[pp.~66--67]{E} conjectured that $r(C_4,K_m)=O(m^{2-\delta})$ for some $\delta>0$.

Alon and R\"odl~\cite[Section~3.2]{AR} observed that for some bipartite graphs $H$ the order of $r_k(H;K_m)$ becomes easier to determine as the number of colours increases.
While the known bounds for $r(C_4,K_m)$ were still polynomially far apart, they determined the order of $r_k(C_{2\ell};K_m)$ for $\ell\in\{2,3,5\}$ and every fixed $k\ge3$~\cite[Theorems~3.4, 3.8 and~3.9]{AR}.
In all these cases it is $(m/\log m)^{\ell/(\ell-1)}$.

For three colours, Shiu, Lam and Li~\cite[Theorem~4.2]{SLL} proved the corresponding upper bound for every fixed $\ell\ge2$.
For $\ell\in\{2,3,5\}$ the work of Alon and R\"odl~\cite[Sections~3.2 and~3.4]{AR} gives a lower bound of order $(m/(\log m)^2)^{\ell/(\ell-1)}$ (see also Lenz and Mubayi~\cite[Table~1]{LM}).
We close this gap for all three cycles.

    \begin{theorem}\label{thm:main}
        For each $\ell\in\{2,3,5\}$, as $m\to\infty$,
        $$
            r(C_{2\ell},C_{2\ell},K_m)
            =\Theta\!\left(\left(\frac{m}{\log m}\right)^{\ell/(\ell-1)}\right).
        $$
    \end{theorem}

Since $C_4\subseteq K_{2,t}$ for $t\ge2$, Theorem~\ref{thm:main} and the upper bound of Shiu, Lam and Li~\cite[Theorem~4.1]{SLL} give
$r_2(K_{2,t};K_m)=\Theta_t((m/\log m)^2)$ for every fixed $t\ge2$.
This settles the case $s=2$ of the question on $K_{s,t}$ in~\cite[Section~9]{CLYY}.

Let $F$ be a path of length $\ell$ and let $F^{(t)}$ consist of $t$ internally disjoint copies of $F$ with common endpoints.
Thus $F^{(t)}=K_{2,t}$ when $\ell=2$, and $F^{(2)}=C_{2\ell}$.
For fixed $\ell,t\ge2$, the Tur\'an bound $\operatorname{ex}(n,F^{(t)})=O_{\ell,t}(n^{1+1/\ell})$ of Faudree and Simonovits~\cite{FS} (Bondy and Simonovits~\cite{BS} for $t=2$) and Alon and R\"odl's lemma~\cite[Lemma~3.3]{AR} give
$$
    r_2(F^{(t)};K_m)=O_{\ell,t}((m/\log m)^{\ell/(\ell-1)}).
$$
For every $\ell\ge2$, is this bound sharp for some fixed $t=t(\ell)$?
This is the special case of~\cite[Question~1.2]{Y} in which $F$ is a path rooted at its endpoints.
Theorem~\ref{thm:main} gives $t=2$ for $\ell\in\{2,3,5\}$.

\subsection*{The reduction to counting independent sets}
Let $I_m(G)$ denote the number of independent $m$-sets in an $n$-vertex graph $G$.
To see where the number of colours enters, take $k$ independent uniform relabellings of $G$ on the same vertex set, as in Alon and R\"odl~\cite[Lemma~3.1]{AR}.
A fixed $m$-set is independent in any given copy with probability $I_m(G)/\binom nm$, so the expected number of common independent $m$-sets is
$$
    \binom nm\left(\frac{I_m(G)}{\binom nm}\right)^k \qquad (m\le n).
$$
If $G$ is $H$-free, an expectation below one gives $r_k(H;K_m)>n$.
The condition is $I_m(G)<\binom nm^{2/3}$ for $k=3$ and $I_m(G)<\sqrt{\binom nm}$ for $k=2$.

We obtain the latter bound under a spectral hypothesis.
Here $J$ is the all-ones matrix.
Throughout the paper, $\|\cdot\|$ denotes the Euclidean norm for vectors and the induced operator norm for matrices.
All logarithms are natural.

    \begin{theorem}\label{thm:count}
        Fix $0<\varepsilon,\beta<1/2$ and $c\ge1$.
        There is a constant $K=K(\varepsilon,c,\beta)>0$ such that the following holds for all sufficiently large $n$.
        Let $n^\varepsilon\le q\le\sqrt n$, and let $G$ be a simple graph on $n$ vertices with adjacency matrix $A$ satisfying $\|A-(q/n)J\|\le c\sqrt q$.
        For $m=\lceil K(n/q)\log q\rceil$, the number $I_m(G)$ of independent sets of size $m$ satisfies
        $$
            I_m(G)\le(\log q)^{-\beta m}\sqrt{\binom nm}.
        $$
    \end{theorem}

The $C_{2\ell}$-free polarity graphs in Section~\ref{sec:polarity} satisfy the spectral hypothesis with $c=3$ and $n\asymp q^\ell$.
Thus $m\asymp q^{\ell-1}\log q$, which gives the exponent in Theorem~\ref{thm:main}.
The example at the end of Section~\ref{sec:count} rules out every $\beta>1/2$, even for $C_4$-free graphs with $c=3$.

Quintero~\cite[Theorem~1]{Q} independently proved Theorem~\ref{thm:main} and its analogue for $K_{s,t}$ with fixed $s\ge2$ and $t>(s-1)!$.
His counting theorem~\cite[Theorem~4]{Q} assumes bounds on degree variance and common neighbourhoods and gives a sharper estimate for the polarity graphs in Section~\ref{sec:polarity}.
In Section~9 of~\cite{Q}, he asks how far the common-neighbourhood assumption can be relaxed at polynomially small densities.
Theorem~\ref{thm:count} gives a slightly weaker bound under a spectral hypothesis alone.

\subsection*{Outline of the proof of Theorem~\ref{thm:count}}
A variant of the Kleitman--Winston algorithm~\cite{KW} (see also~\cite[Section~2]{S}) assigns to each independent $m$-set a small subset $F$, its \emph{fingerprint}.
From $F$ we can recover a set $H$, the \emph{remainder}, containing the other vertices of the independent set.
Within $H$, each vertex has few neighbours compared with what the density of $G$ would suggest.
The spectral bound limits the size of $H$ and hence the number of ways to complete $F$.

The difficulty is to count the fingerprints.
Allowing every set of the right size as a possible fingerprint gives too weak a bound on $I_m(G)$.
For the polarity graphs in Section~\ref{sec:polarity}, the direct bound on $I_m(G)$ due to Alon and R\"odl~\cite[Theorem~2.1]{AR} also falls short.

No edge joins $F$ to $H$, so knowing even part of $H$ restricts the choices for $F$.
Shangguan~\cite[Sections~3, 5 and~6]{Sh} used the same observation in a denser graph to obtain a lower bound for $r(4,t)$.
Han, Ihringer and Van Maldeghem~\cite[Theorem~1.1 and Remark~2.4]{HIM} constructed an optimally pseudorandom $K_4$-free graph on an affine part of the dual split Cayley hexagon.
Using a variant of the random bipartitions they proposed, Shangguan obtained a regular $K_4$-free spanning subgraph of degree $\Theta(n^{4/5})$ in the distance-four graph on all points of the hexagon.

For each sufficiently large remainder size, Shangguan used the geometry of the hexagon to find a small family of sets.
He assigned each $F$ to a member $C$ containing at least a fixed proportion of $H$, then sampled vertices of $C$ and deleted their neighbourhoods.
Conditional on the sample lying in $H$, every vertex of $F$ survives and, with high probability, the total number of surviving vertices is small compared with the order of the graph.
Averaging over a common sample bounds the number of fingerprints assigned to $C$.

In Lemma~\ref{lem:family} we construct suitable families using only the spectral hypothesis.
The proportion of $H$ that we require $C$ to contain may tend to zero.
For a fixed fingerprint size, smaller remainders leave fewer ways to complete $F$, so we can afford smaller intersections (Proposition~\ref{prop:counting}).

To control overlaps, we first remove common neighbourhoods meeting $H$ in many vertices.
If their union covers enough of $H$, we take it as $C$.
Otherwise we sample vertices from what remains of $H$ and delete their neighbourhoods from the whole graph $G$.

We use a short sample to construct $C$, since each possible outcome gives a candidate for the family.
This may leave too many survivors.
We choose a smallest set $C$ of survivors such that the restriction of $A-(q/n)J$ to the remaining survivors has norm at most a prescribed fraction of the original bound.
This choice depends only on the sample.
We show that for some sample, $C$ is small and contains sufficiently many vertices of $H$.

\subsection*{Structure of the paper}
Section~\ref{sec:polarity} deduces Theorem~\ref{thm:main} from Theorem~\ref{thm:count}.
In Section~\ref{sec:sparse} we construct the families of sets used in Section~\ref{sec:count} to count fingerprints and prove Theorem~\ref{thm:count}.

\section{Polarity graphs}\label{sec:polarity}

For $\ell=2,3,5$, we follow Alon and R\"odl~\cite[Sections~3.2 and 3.4]{AR} and take, respectively,
$$
    q=2^a,\qquad q=2^{2a+1},\qquad q=3^{2a+1}
    \qquad (a=1,2,\ldots).
$$
For each such $q$ there is a generalised $(\ell+1)$-gon of order $q$ admitting a polarity~\cite[Section~3]{LUW}.
Its incidence graph joins each point to the lines through it.
It is $(q+1)$-regular and bipartite, with $n=1+q+\cdots+q^\ell$ vertices in each part, diameter $\ell+1$ and girth $2\ell+2$.
A polarity is an automorphism $\pi$ of order two interchanging the two parts.

The polarity graph $G$ has the points as vertices.
Distinct points $x,y$ are adjacent if $x$ is incident with $\pi(y)$.
This relation is symmetric since applying $\pi$ interchanges the roles of $x$ and $y$.
If $x_1x_2\cdots x_{2j}x_1$ is a cycle in $G$, then
$$
    x_1,\ \pi(x_2),\ x_3,\ \pi(x_4),\ \ldots,\ x_{2j-1},\
    \pi(x_{2j}),\ x_1
$$
is a cycle of the same length in the incidence graph.
Indeed, its points are distinct, and so are its lines since $\pi$ is injective.
Hence $2j\ge 2\ell+2$, so $G$ is $C_{2\ell}$-free.

To verify the norm bound, index each line $\pi(x)$ by $x$.
The incidence matrix $M$ is symmetric and agrees with the adjacency matrix $A$ of $G$ off the diagonal.
The incidence graph has adjacency matrix $T$ with zero diagonal blocks and both off-diagonal blocks $M$.
Let $A_i$ be the zero-one matrix of pairs at distance $i$, so $A_0=I$ and $A_1=T$.
The $(x,y)$-entry of $TA_i$ counts neighbours of $x$ at distance $i$ from $y$.
By bipartiteness, this entry vanishes unless $x$ and $y$ are at distance $i+1$ or $i-1$.
For $i<\ell$, the girth condition gives a unique shortest path in either case.
At distance $i+1$ exactly one neighbour of $x$ is closer to $y$.
At positive distance $i-1$ exactly $q$ neighbours of $x$ are farther from $y$.
Hence
$$
    TA_1=A_2+(q+1)I,\qquad TA_i=A_{i+1}+qA_{i-1}\quad(2\le i<\ell).
$$

Define $f_0(x)=1$, $f_1(x)=x$ and $f_i(x)=xf_{i-1}(x)-qf_{i-2}(x)$ for $i\ge2$.
Induction on $i$ gives
$$
    f_i(T)=A_i+A_{i-2}+\cdots+A_{i\bmod 2}
    \qquad (0\le i\le\ell).
$$
The incidence graph has diameter $\ell+1$, so $f_\ell(T)$ is the sum of the matrices $A_i$ over all distances $i$ of the same parity as $\ell$.
By bipartiteness, each block is either zero or $J$.
If $Mv=\lambda v$ with $v\ne0$ perpendicular to the all-ones vector $\mathbf1$, then $T(v,v)=\lambda(v,v)$ and $f_\ell(T)(v,v)=0$.
Thus $f_\ell(\lambda)=0$.
For the three values of $\ell$ we have
$$
    f_2(x)=x^2-q,\quad f_3(x)=x(x^2-2q),\quad
    f_5(x)=x(x^2-q)(x^2-3q),
$$
so $|\lambda|\le\sqrt{3q}$.
On the span of $\mathbf1$, the matrix $M-(q/n)J$ has eigenvalue $1$ since $M\mathbf1=(q+1)\mathbf1$.
Together with $\|M-A\|\le1$, this gives
$$
    \|A-(q/n)J\|\le 1+\sqrt{3q}\le3\sqrt q.
$$

For comparison, we retain the loops of $M$, counting each once towards the degree and ignoring it when testing independence.
For $d=q+1$, $\lambda=\sqrt{3q}$ and $m=\lceil K(n/q)\log q\rceil\ge 2n\log n/d$ with $K$ fixed and sufficiently large, Alon and R\"odl~\cite[Theorem~2.1]{AR} give
$$
    I_m(G)\le B_m:=
    \left(\frac{emd^2}{4\lambda n\log n}\right)^{2n\log n/d}
    \left(\frac{2e\lambda n}{md}\right)^m.
$$
The bases are of order $\sqrt q$ and $\sqrt q/\log q$, respectively.
Since $2n\log n/(dm)=2\ell/K+O_{\ell,K}(q^{-1})$ and $\binom nm^{1/(2m)}\asymp\sqrt{q/\log q}$,
$$
    \left(\frac{B_m}{\sqrt{\binom nm}}\right)^{1/m}
    =\Theta_{\ell,K}\!\left(\frac{q^{\ell/K}}{\sqrt{\log q}}\right)\longrightarrow\infty.
$$
Thus their estimate does not suffice for two relabellings.

\begin{proof}[Proof of Theorem~\ref{thm:main}]
    It remains to prove the lower bound.
    Since $q^2\le n\le q^6$, Theorem~\ref{thm:count} applies with $\varepsilon=1/6$, $c=3$ and $\beta=1/4$.
    Put $m_q=\lceil K(n/q)\log q\rceil$.
    Let $\sigma$ be a uniform random permutation of $V(G)$.
    By the relabelling argument in Section~1, the expected number of independent $m_q$-sets common to $G$ and $\sigma(G)$ is
    $$
        \frac{I_{m_q}(G)^2}{\binom{n}{m_q}}\le(\log q)^{-m_q/2}=o(1).
    $$
    Fix a permutation for which there is no such set.
    Colour $E(G)$ red, $E(\sigma(G))\setminus E(G)$ blue and all other edges green.
    The red and blue graphs are $C_{2\ell}$-free, and a green $K_{m_q}$ would be independent in both copies.
    Hence $r(C_{2\ell},C_{2\ell},K_{m_q})>n$.

    For any sufficiently large $m$, choose the largest admissible $q$ with $m_q\le m$ and let $q^+$ be the next admissible value.
    Since $m_q\le m<m_{q^+}$, $q^+\le9q$ and $m_q\asymp q^{\ell-1}\log q$, we have $m\asymp q^{\ell-1}\log q$ and $\log m\sim(\ell-1)\log q$.
    By monotonicity,
    \begin{equation*}
        r(C_{2\ell},C_{2\ell},K_m)\ge r(C_{2\ell},C_{2\ell},K_{m_q})>n
        \asymp q^\ell\asymp(m/\log m)^{\ell/(\ell-1)}.\qedhere
    \end{equation*}
\end{proof}

\section{Locating a sparse set}\label{sec:sparse}

Let $G$ be an $n$-vertex graph with adjacency matrix $A$ satisfying the spectral hypothesis of Theorem~\ref{thm:count}, and write $V=V(G)$.
For $U\subseteq V$, let $d_U(x)=|N(x)\cap U|$, let $\one_U$ be its indicator vector and let $D_U$ be the diagonal projection onto $U$.
Put $p=q/n$ and $P=4c\sqrt q/p$.
For every nonempty $U\subseteq V$, the spectral bound gives
$$
    \sum_{v\in V}(d_U(v)-p|U|)^2
    =\|(A-pJ)\one_U\|^2
    \le c^2q|U|.
$$
Each vertex with $d_U(v)<p|U|/2$ contributes at least $p^2|U|^2/4$ to the squared norm.
Hence
\begin{equation}\label{eq:low}
    \big|\{v:d_U(v)<p|U|/2\}\big|\le
    \frac{4c^2q}{p^2|U|}=\frac{P^2}{4|U|}.
\end{equation}

If $U$ is a known nonempty subset of the remainder $H$, then~\eqref{eq:low} confines the fingerprint $F$ to at most $P^2/(4|U|)$ possible vertices, since $d_U(v)=0$ for every $v\in F$.
We shall only know a set $C$ for which $C\cap H$ is large.

    \begin{lemma}[Locating sparse sets]\label{lem:family}
        Fix $0<\varepsilon<1/2$ and $c\ge1$.
        For all sufficiently large $n$, let $n^\varepsilon\le q\le\sqrt n$, and let $G$ be a simple graph on $n$ vertices with adjacency matrix $A$ satisfying $\|A-(q/n)J\|\le c\sqrt q$.
        Put $p=q/n$, $P=4c\sqrt q/p$ and $\rho=10^{-4}$.
        For each integer $z\ge\lceil\log\log q\rceil$ with $Pe^{202z}<n$, put $L=e^z$.
        There is a family $\mathcal C_z$ of at most $n^{202z/p}$ subsets of $V(G)$, each of size at most $PL^{202}$, such that every $H\subseteq V(G)$ with
        $$
            h=|H|\ge P/L,\qquad \Delta(G[H])\le\rho ph
        $$
        satisfies $|C\cap H|\ge PL^{-202}$ for some $C\in\mathcal C_z$.
    \end{lemma}

In Section~\ref{sec:count} we assign each fingerprint $F$ with remainder $H$ as above to a set $C\in\mathcal C_z$ satisfying the intersection bound.
We use the same $b=\lceil4p^{-1}\log n\rceil$ independent uniform draws from $C$ for all fingerprints assigned to $C$.
For each fixed $F$, all draws lie in $H$ with probability $(|C\cap H|/|C|)^b\ge L^{-404b}$, in which case deleting their neighbourhoods leaves $F$ intact.
In the count we pay the reciprocal of this probability, at most $L^{404b}=n^{O(z/p)}$.

In our construction of $\mathcal C_z$ we count the possible samples themselves.
Suppose we take $t$ independent uniform draws from $H$ and delete their neighbourhoods.
The expected number of survivors with at least $ph/2$ neighbours in $H$ is at most $ne^{-pt/2}$.
For $z=\lceil\log\log q\rceil$, the least $t$ for which this bound is at most $PL^{202}$ has order $p^{-1}\log q$.
Counting one candidate per tuple in $V^t$ gives the required bound $n^t\le n^{202z/p}$ only for $t\le 202z/p=O(p^{-1}\log\log q)$.
We therefore use a shorter sample and select a subset of the survivors.

\smallskip
\noindent\emph{Proof of Lemma~\ref{lem:family}.}
Fix $G$ and $z$ as in the lemma and put $s=\sqrt q$ and $B=(A-pJ)/(cs)$.
Then $\|B\|\le1$ and $\sqrt{\Delta(G)}\le cs+p\sqrt n\le cs+1$, by considering the Euclidean norms of the columns of $A$.
Since $PL^{202}<n$ and $n/P=s/(4c)$, we have $\log q\le L<q^{1/404}$, so $\log n\le L/\varepsilon$.
All estimates below are uniform in $z$.

Put $k=\lceil100z/p\rceil$ and define $\mathcal C_z$ before fixing $H$.
\begin{itemize}
    \item Put $b_0=\lfloor1/p\rfloor$.
    Include each set of size at most $PL^{202}$ that is a union of at most $b_0$ common neighbourhoods $N(a)\cap N(b)$.
    We allow $a=b$.
    \item For each $Q\in V^{2k}$, let $W=W(Q)$ consist of the vertices with no neighbour among the entries of $Q$.
    Choose a set $C=C(Q)\subseteq W$ of minimum cardinality such that
    \begin{equation}\label{eq:res}
        \|D_{W\setminus C}BD_{W\setminus C}\|\le L^{-4}.
    \end{equation}
    Break ties by a fixed order.
    Include $C$ if $|C|\le PL^{202}$.
\end{itemize}
The choice $C=W$ is always feasible, so~\eqref{eq:res} holds for every tuple, even if $C(Q)$ is too large to be included.
Since $2k\le200z/p+2$ and $z/p\to\infty$, we have $|\mathcal C_z|\le\sum_{j=0}^{b_0}n^{2j}+n^{2k}\le n^{202z/p}$.

\subsection{Common neighbourhoods}
Fix $H$ as in Lemma~\ref{lem:family}.
Since $d_H(x)<ph/2$ for every $x\in H$, \eqref{eq:low} gives $h\le P^2/(4h)$ and hence $h\le P/2$.
Deleting the neighbourhood of a uniform random vertex of $H$ removes both $a$ and $b$ with probability $|N(a)\cap N(b)\cap H|/h$.
We first remove common neighbourhoods to control these overlaps.
Put $\tau=sL^{-45}$, which tends to infinity since $L<q^{1/404}$.
Starting with $H'=H$, we continue until the union of the removed sets suffices or
\begin{equation}\label{eq:smooth}
    \big|\{v\in V:d_U(v)\ge\tau\}\big|<\tau
    \quad\text{for every } U\subseteq H'\text{ with }|U|\le 3cs .
\end{equation}
We use~\eqref{eq:smooth} to bound overlaps in the matrix estimate of Section~\ref{sec:overlaps} and to control joint survival probabilities in Section~\ref{sec:intersection}.

If~\eqref{eq:smooth} fails, take such a set $U$ and a set $X$ of $\lceil\tau\rceil$ vertices with at least $\tau$ neighbours each in $U$.
Choose $a,b$ independently and uniformly from $X$ and put $Z=N(a)\cap N(b)$.
Cauchy--Schwarz gives
$$
    \E |Z\cap U|=\sum_{u\in U}\left(\frac{d_X(u)}{|X|}\right)^2
    \ge \frac{\tau^2}{|U|}\ge \frac{sL^{-90}}{3c}.
$$
On the other hand, the spectral bound yields
$$
    \E |Z|=\frac{\|A\one_X\|^2}{|X|^2}
    \le \left(p\sqrt n+\frac{cs}{\sqrt{|X|}}\right)^2=O_c(sL^{45}).
$$
Markov's inequality gives $\Prb(|Z|>sL^{140})=O_c(L^{-95})$.
Since $|U|\le 3cs$, we obtain
$$
    \E\big[|Z\cap U|\one_{\{|Z|\le sL^{140}\}}\big]
    \ge \frac{sL^{-90}}{3c}-O_c(sL^{-95})\ge sL^{-91}.
$$
Fix a pair for which $|Z|\le sL^{140}$ and $|Z\cap U|\ge sL^{-91}$.
Record $Z$ and replace $H'$ by $H'\setminus Z$.

Repeat until we have recorded $b_0$ sets, $|H'|\le h/2$, or~\eqref{eq:smooth} holds.
If either of the first two conditions holds, let $C$ be the union of the recorded sets.
Since the portions removed from $H'$ are disjoint and $b_0\ge1/(2p)$,
$$
    |C|\le b_0sL^{140}\le PL^{202},\qquad
    |C\cap H|=h-|H'|\ge\min\{b_0sL^{-91},h/2\}\ge PL^{-202}.
$$
Thus $C\in\mathcal C_z$ has the required intersection.
In the remaining case \eqref{eq:smooth} holds and
\begin{equation}\label{eq:remain}
    h'=|H'|\ge h/2\ge P/(2L),\qquad
    \Delta(G[H'])\le 2\rho ph'.
\end{equation}

\subsection{A matrix estimate}\label{sec:matrix}
Fix the resulting $H'$ and draw the $2k$ entries of $Q$ independently and uniformly from $H'$ with replacement.
Write $W=W(Q)$.
We compare $C(Q)$ with the set of survivors having few neighbours in $H'$.
Put
$$
    O=\{x\in V:d_{H'}(x)\ge ph'/2\},\qquad C'=W\setminus O.
$$
By~\eqref{eq:remain}, $H'\cap O=\varnothing$, so $C'$ contains $W\cap H'$.
Moreover,~\eqref{eq:low} and~\eqref{eq:remain} give
$$
    |C'|\le |V\setminus O|\le P^2/(4h')\le PL/2.
$$
The set $C(Q)$ is determined by $Q$ alone.
The definition of $C'$ also involves $H'$.
We shall show that with probability at least $1-2n^{-3}$,
$$
    \|D_{W\cap O}BD_{W\cap O}\|\le L^{-4}.
$$
Since $W\setminus C'=W\cap O$, this gives $|C(Q)|\le |C'|\le PL/2$ by minimality.

To prove this norm bound, we use the first $k$ draws to restrict the rows of $B$ and the last $k$ to restrict its columns.
With the rows fixed, deleting columns subtracts a positive semidefinite matrix from the Gram matrix of the rows.
We use the first batch to control the conditional second moments of these decrements.

For symmetric matrices write $M\preceq N$ if $N-M$ is positive semidefinite.

    \begin{lemma}\label{lem:trace}
        Fix $0<\alpha\le1$ and $v\ge0$.
        Let $I\succeq R_0\succeq\cdots\succeq R_k\succeq0$ be random symmetric matrices of order $n$ adapted to a filtration $(\mathcal F_i)_{i=0}^k$.
        Write $Y_i=R_i-R_{i+1}$ and $\E_i=\E[\,\cdot\mid\mathcal F_i]$.
        Suppose that for each $0\le i<k$ we have almost surely
        $$
            \E_iY_i=\alpha R_i,\qquad \E_iY_i^2\preceq \alpha v I.
        $$
        For $u>0$ and $0<\eta<1$,
        $$
            \Prb\left(\|R_k\|>e^{-\alpha k}+\frac{v}{2u}+u\log(n/\eta)\right)\le\eta .
        $$
    \end{lemma}

\begin{proof}
    For $x\ge0$ we have $e^{-x}\le1-x+x^2/2$.
    Applying this to the eigenvalues of $Y_i/u$ and using the Golden--Thompson inequality, we obtain
    $$
        \E_i\tr e^{R_{i+1}/u}
        \le \tr\left(e^{R_i/u}\E_i e^{-Y_i/u}\right)
        \le \left(1+\frac{\alpha v}{2u^2}\right)\tr e^{R_i/u}
        -\alpha\tr\left(e^{R_i/u}R_i/u\right).
    $$
    Put $a_i=n^{-1}\E\tr e^{R_i/u}$.
    Given $R_i$, choose an eigenvalue $X$ of $e^{R_i/u}$ uniformly, counting multiplicities.
    Then $\E X=a_i$, so Jensen's inequality gives
    $$
        n^{-1}\E\tr(e^{R_i/u}R_i/u)=\E(X\log X)\ge a_i\log a_i.
    $$
    Hence
    $$
        a_{i+1}\le a_i\left(1+\frac{\alpha v}{2u^2}-\alpha\log a_i\right)
        \le a_i\exp\left(\frac{\alpha v}{2u^2}-\alpha\log a_i\right).
    $$
    Taking logarithms gives $\log a_{i+1}\le(1-\alpha)\log a_i+\alpha v/(2u^2)$.
    Since $\log a_0\le1/u$, we have $\log a_k\le e^{-\alpha k}/u+v/(2u^2)$.
    The result follows from Markov's inequality and $\tr e^{R_k/u}\ge e^{\|R_k\|/u}$.
\end{proof}

\subsection{Overlaps of neighbourhoods}\label{sec:overlaps}
Several vertices may be deleted by a single draw.
To compute the first two moments of the resulting matrix decrement, we modify the deletion rule so that each remaining vertex of $O$ has the same probability of deletion.
Put $r=\lceil ph'/2\rceil$.
By~\eqref{eq:remain} and $h'\le P/2$,
$$
    s/L\le r\le 3cs.
$$
Before revealing $Q$, fix for each $x\in O$ an $r$-set $T_x\subseteq N(x)\cap H'$.
Put $T_x=\varnothing$ for $x\notin O$.
For $b\in H'$ let $P_b$ be the diagonal projection onto $\{x:b\in T_x\}\subseteq N(b)$.
Thus $\sum_{b\in H'}P_b=rD_O$.

Use the two batches of $k$ draws from $Q$ separately.
In each batch start with $U_0=O$ and, when $b$ is drawn, remove those $x\in U_i$ for which $b\in T_x$.
Thus $D_{U_{i+1}}=D_{U_i}(I-P_b)$.
Write $S$ and $T$ for the final sets in the first and second batches, respectively.
A vertex of $O$ that survives deletion of the full neighbourhoods also survives both modified processes, since $T_x\subseteq N(x)$.
Consequently, for $D_*=D_{W\cap O}$,
$$
    W\cap O\subseteq S\cap T,\qquad
    D_*BD_*=D_*(D_SBD_T)D_*,\qquad \|D_*BD_*\|\le\|D_SBD_T\|.
$$
To describe which vertices can be deleted together, define
$$
    \Gamma_{xy}=\frac{|T_x\cap T_y|}{r},\qquad
    \Phi(M)=\frac1r\sum_{b\in H'}P_bMP_b=\Gamma\circ M,
$$
where $\circ$ denotes entrywise multiplication.
For $x,y\in O$, the entry $\Gamma_{xy}$ is the conditional probability that $b\in T_y$ given $b\in T_x$, where $b$ is uniform on $H'$.
The sum defining $\Phi$ shows that it preserves the positive semidefinite order and that $\Phi(I)=D_O$.
Also, $\Gamma$ is symmetric with entries in $[0,1]$, and
\begin{equation}\label{eq:overlap}
    \sum_y \Gamma_{xy}^2=O_c(sL),\qquad
    |\{y:\Gamma_{xy}>L^{-44}\}|<\tau .
\end{equation}
Indeed, for $x\in O$ the sum of the squares in row $x$ is bounded by $\|A\one_{T_x}\|^2/r^2\le (p\sqrt n+cs/\sqrt r)^2=O_c(sL)$.
Also, $\Gamma_{xy}>L^{-44}$ implies $d_{T_x}(y)\ge rL^{-44}\ge\tau$, so the last assertion follows from \eqref{eq:smooth}.

To determine what we need from the first batch, fix its outcome $S$ and consider one draw of the second batch.
For a current column set $U\subseteq O$, put $Z=D_SBD_U$.
The Gram matrix $ZZ^{\mathsf T}$ decreases by $ZP_bZ^{\mathsf T}$ when $b$ is drawn.
Since $Z^{\mathsf T}Z=D_UBD_SBD_U$ and $ZP_bD_U=ZP_b$, we have
$$
    (ZP_bZ^{\mathsf T})^2=ZP_b BD_SB P_b Z^{\mathsf T},\qquad
    \frac1{h'}\sum_{b\in H'}P_b BD_SB P_b=\frac r{h'}\Phi(BD_SB).
$$
Thus we need the first batch to make $\|\Phi(BD_SB)\|$ small.
In that batch we track $\Phi(BD_U B)$ as the row set $U$ shrinks, so the decrement is $\Phi(BD_U P_b B)$.
The next estimate is uniform in $U$.

    \begin{claim}
        For the sets $T_x$ fixed above and every $U\subseteq O$,
        $$
            \frac1r\sum_{b\in H'}\big(\Phi(BD_U P_b B)\big)^2\preceq L^{-43} I.
        $$
    \end{claim}

\begin{proof}
    For a real unit vector $f$, put $v_i(j)=\Gamma_{ij}f_j$ and $g_{iy}=|B_{iy}(Bv_i)_y|$.
    Then
    $$
        |(\Phi(BD_U P_b B)f)_i|
        =\left|\sum_{\substack{y\in U\\ b\in T_y}}B_{iy}(Bv_i)_y\right|
        \le \sum_{y:\ b\in T_y}g_{iy}.
    $$
    On squaring the right-hand side, the term indexed by $y,y'$ occurs for precisely $|T_y\cap T_{y'}|=r\Gamma_{yy'}$ choices of $b$.
    Hence
    \begin{align}
        \frac1r\sum_{b\in H'}\|\Phi(BD_U P_b B)f\|^2
        &\le \sum_{i,y,y'}\Gamma_{yy'}g_{iy}g_{iy'}\notag\\
        &\le L^{-44}\sum_i\Big(\sum_y g_{iy}\Big)^2+
        \tau\sum_{i,y}g_{iy}^2. \label{eq:split}
    \end{align}
    For the pairs with $\Gamma_{yy'}>L^{-44}$ we used \eqref{eq:overlap}, symmetry and $2g_{iy}g_{iy'}\le g_{iy}^2+g_{iy'}^2$.

    For the first sum in~\eqref{eq:split}, let $D=(|B_{ij}|)_{ij}$.
    We have
    $$
        \sum_y g_{iy}\le\sum_j(D^2)_{ij}\Gamma_{ij}|f_j|
        =(\Phi(D^2)|f|)_i.
    $$
    Since $p\le1/2$, every entry of $D$ is at least $p/(cs)$ and hence $\|D\|\ge s/c$.
    We only need to bound $\|DP_b\|$, where $P_b$ is supported on $N(b)$ and thus retains at most $\Delta(G)$ columns.
    Since $D\le B+2pJ/(cs)$ entrywise, for every real vector $v$ we have
    $$
        |DP_bv|\le DP_b|v|\le (B+2pJ/(cs))P_b|v|
    $$
    coordinatewise.
    Taking norms and using $p\sqrt n=q/\sqrt n\le1$ and $\sqrt{\Delta(G)}\le cs+1$, we get
    $$
        \|DP_b\|\le\|BP_b\|+\frac{2p}{cs}\|JP_b\|
        \le 1+\frac{2p}{cs}\sqrt{n\Delta(G)}\le5.
    $$
    Since $P_b^2=P_b$, we have $\|DP_bv\|\le5\|P_bv\|$ for every $v$, whence $P_bD^2P_b\preceq25P_b$.
    Thus
    $$
        0\preceq\Phi(D^2)=\frac1r\sum_b(DP_b)^{\mathsf T}(DP_b)
        \preceq\frac{25}r\sum_bP_b=25D_O.
    $$
    It follows that $\sum_i(\sum_y g_{iy})^2\le25^2$.
    For the second sum, $|B_{iy}|\le1/(cs)$, $\|B\|\le1$ and \eqref{eq:overlap} give
    $$
        \sum_{i,y}g_{iy}^2\le\frac1{c^2s^2}\sum_i\|Bv_i\|^2
        \le\frac1{c^2s^2}\sum_j f_j^2\sum_i\Gamma_{ij}^2=O_c(L/s).
    $$
    Since $\tau=sL^{-45}$, the right-hand side of \eqref{eq:split} is $O_c(L^{-44})\le L^{-43}$ for large $n$.
    The matrices $\Phi(BD_U P_b B)$ are symmetric, so this proves the claim.
\end{proof}

\subsection{Two rounds of sampling}
Put $\alpha=r/h'\ge p/2$.
In each batch let $\mathcal F_i$ record the first $i$ draws of that batch, together with all draws of the first batch if we are in the second.
Conditional on $\mathcal F_i$, the set $U_i$ is fixed and the next draw $b$ is uniform on $H'$.
In particular,
$$
    \E_iP_b=\frac1{h'}\sum_{b\in H'}P_b=\alpha D_O.
$$

For the first batch put $R_i=\Phi(BD_{U_i}B)$.
Since $0\preceq BD_{U_i}B\preceq B^2\preceq I$ and $\Phi(I)=D_O$, we have $I\succeq R_i\succeq R_{i+1}\succeq0$.
Here $Y_i=R_i-R_{i+1}=\Phi(BD_{U_i}P_b B)$, so $\E_iY_i=\alpha R_i$.
Applying the claim of Section~\ref{sec:overlaps} to $U_i$ gives
$$
    \E_iY_i^2=\frac1{h'}\sum_{b\in H'}\big(\Phi(BD_{U_i}P_b B)\big)^2
    \preceq\frac{r}{h'}L^{-43}I=\alpha L^{-43}I.
$$
Taking $u=L^{-22}$ and $\eta=n^{-3}$ in Lemma~\ref{lem:trace}, we obtain, except with probability at most $n^{-3}$,
\begin{equation}\label{eq:first}
    \|\Phi(BD_SB)\|
    \le L^{-50}+\tfrac12 L^{-21}+4L^{-22}\log n\le L^{-20}.
\end{equation}
Here $\alpha k\ge50z$ and $\log n\le L/\varepsilon$.

Fix any first batch for which \eqref{eq:first} holds.
For the second batch put $Z_i=D_SBD_{U_i}$ and $R_i=Z_iZ_i^{\mathsf T}$.
Again $I\succeq R_i\succeq R_{i+1}\succeq0$, and $Y_i=Z_iP_b Z_i^{\mathsf T}$ satisfies $\E_iY_i=\alpha R_i$.
By the calculation in Section~\ref{sec:overlaps} and~\eqref{eq:first},
$$
    \E_iY_i^2=\alpha Z_i\Phi(BD_SB)Z_i^{\mathsf T}
    \preceq\alpha L^{-20}R_i\preceq\alpha L^{-20}I .
$$
Applying Lemma~\ref{lem:trace} with $u=L^{-10}$ and $\eta=n^{-3}$ gives, with conditional probability at least $1-n^{-3}$,
$$
    \|D_SBD_T\|^2=\|R_k\|\le
    L^{-50}+\tfrac12 L^{-10}+4L^{-10}\log n\le L^{-8}.
$$

Restricting to $W\cap O\subseteq S\cap T$ and adding the two failure probabilities gives
\begin{equation}\label{eq:small}
    \Prb\big(\|D_{W\cap O}BD_{W\cap O}\|>L^{-4}\big)\le 2n^{-3}.
\end{equation}
On the complementary event, $|C(Q)|\le |C'|\le PL/2$ by minimality.
It follows that $\Prb(C(Q)\notin\mathcal C_z)\le2n^{-3}$.

\subsection{The size of the intersection}\label{sec:intersection}
The comparison with $C'$ bounds $|C(Q)|$ but does not tell us how many survivors in $H'$ lie in $C(Q)$.
We now average over all $2k$ draws, without conditioning on~\eqref{eq:first} or on the size of $C(Q)$.

For $x\in H'$ let $w_x=\Prb(x\in W)=(1-d_{H'}(x)/h')^{2k}$.
By~\eqref{eq:remain} and $pk\le100z+p$,
$$
    \log w_x\ge 2k\log(1-2\rho p)\ge-8\rho pk\ge-z/4.
$$
Thus $\E|W\cap H'|\ge h'L^{-1/4}$.
To see why this estimate alone does not suffice, put $Z=(W\setminus C(Q))\cap H'$.
Applying~\eqref{eq:res} to $\one_Z$ gives
$$
    p|Z|^2\le 2e(G[Z])+csL^{-4}|Z|
    \le (2\rho ph'+csL^{-4})|Z|.
$$
The resulting bound $|Z|\le 2\rho h'+(cs/p)L^{-4}$ eventually exceeds $h'L^{-1/4}$.

We therefore weight the survivors so that the expected total weight is $h'$.
For $x\in H'$ put $X_x=\one_{\{x\in W\}}/w_x$, and put $X_x=0$ otherwise.
Then
$$
    X_x\le L^{1/4},\qquad \E\sum_{x\in H'}X_x=h',\qquad
    \E\|X\|^2=\sum_{x\in H'}w_x^{-1}\le h'L^{1/4}.
$$

To bound the expected weight outside $C(Q)$ using~\eqref{eq:res}, we first estimate $\E X^{\mathsf T}AX$.
For $x,y\in H'$ let $u_x=d_{H'}(x)/h'$ and $d_{xy}=|N(x)\cap N(y)\cap H'|$.
A single draw misses both neighbourhoods with probability $1-u_x-u_y+d_{xy}/h'$.
The draws are independent, so if $d_{xy}<\tau$, then
$$
    \E X_xX_y=
    \left(\frac{1-u_x-u_y+d_{xy}/h'}{(1-u_x)(1-u_y)}\right)^{2k}
    \le \exp\left(\frac{2k\tau}{h'(1-2\rho p)^2}\right)=1+o(1),
$$
since $k\tau/h'=O(zL^{-44})$.
For every $x\in H'$, the set $U=N(x)\cap H'$ has size at most $\rho ph\le 3cs$.
Since $d_{xy}=d_U(y)$, condition~\eqref{eq:smooth} gives fewer than $\tau$ vertices $y\in H'$ with $d_{xy}\ge\tau$ for each $x$.
For these pairs use $\E X_xX_y\le L^{1/4}\E X_y=L^{1/4}$.
There are at most $2\rho p(h')^2$ ordered adjacent pairs in $H'$ by~\eqref{eq:remain}, and fewer than $h'\tau$ ordered pairs of codegree at least $\tau$ in $H'$.
Thus, using $ph'\ge2cs/L$,
\begin{equation}\label{eq:energy}
    \E X^{\mathsf T}AX
    \le (1+o(1))\,2\rho p(h')^2+h'\tau L^{1/4}
    \le (2\rho+o(1))p(h')^2 .
\end{equation}

Put $C=C(Q)$ and $Y=D_{W\setminus C}X$.
Since \eqref{eq:res} holds for every tuple and $A$ is entrywise nonnegative,
$$
    p\left(\sum_x Y_x\right)^2\le Y^{\mathsf T}AY+csL^{-4}\|Y\|^2
    \le X^{\mathsf T}AX+csL^{-4}\|X\|^2.
$$
The expectation of the last term is at most $csL^{-15/4}h'\le L^{-11/4}p(h')^2/2$.
By Jensen's inequality and~\eqref{eq:energy},
$$
    p\left(\E\sum_x Y_x\right)^2\le p\E\left(\sum_x Y_x\right)^2\le(2\rho+o(1))p(h')^2.
$$
Since $X$ is supported on $W\cap H'$, it follows that
$$
    \E\sum_{x\in C}X_x=h'-\E\sum_x Y_x
    \ge (1-\sqrt{2\rho}-o(1))h'.
$$
We can now discard the tuples with $C\notin\mathcal C_z$, as their probability is at most $2n^{-3}$ by~\eqref{eq:small} and $\sum_{x\in H'}X_x\le h'L^{1/4}$.
Hence
$$
    \E\left[\one_{\{C\in\mathcal C_z\}}\sum_{x\in C}X_x\right]
    \ge (1-\sqrt{2\rho}-o(1))h'-2n^{-3}h'L^{1/4}>h'/2.
$$
Some tuple therefore gives $C\in\mathcal C_z$ with
$$
    |C\cap H|\ge |C\cap H'|\ge \tfrac12 h'L^{-1/4}
    \ge \tfrac14 PL^{-5/4}\ge PL^{-202}.
$$
This completes the proof of Lemma~\ref{lem:family}.\hfill$\square$

\section{Counting independent sets}\label{sec:count}

We count fingerprints by averaging over a common sample, an idea also used by Shangguan~\cite[proof of Lemma~6.1]{Sh}.
A fingerprint $F$ with remainder $H$ accounts for at most $\binom{|H|}{m-|F|}$ independent $m$-sets.
As $|H|$ decreases, the saving in this factor allows us to use a larger family of sets and require a smaller intersection with $H$.

    \begin{proposition}\label{prop:counting}
        For every $0<\rho<1/2$ and $a\ge1$ there is a constant $K_0=K_0(\rho,a)>0$ with the following property.
        Let $G$ be a simple graph on $n\ge2$ vertices, let $0<p\le1$ and $1\le P\le n$, and let $z_0\ge1$ be an integer.
        Suppose that the following two conditions hold.
        \begin{enumerate}
            \item[\textup{(i)}] For every nonempty $S\subseteq V(G)$,
            $$
                \big|\{v\in V(G):|N(v)\cap S|<p|S|/2\}\big|\le P^2/|S|.
            $$
            \item[\textup{(ii)}] For every integer $z\ge z_0$ with $Pe^{az}<n$, there is a family $\mathcal C_z$ of at most $n^{az/p}$ subsets of $V(G)$, each of size at most $Pe^{az}$, such that whenever $H\subseteq V(G)$ satisfies
            $$
                |H|\ge Pe^{-z},\qquad \Delta(G[H])\le\rho p|H|,
            $$
            some $C\in\mathcal C_z$ satisfies $|H\cap C|\ge Pe^{-az}$.
        \end{enumerate}
        Then for each integer $m$ with $K_0p^{-1}\log n\le m\le n$, the number of independent $m$-sets satisfies
        $$
            I_m(G)\le\frac{2^{m+1}P^m}{m!}\,n^{K_0z_0/p}.
        $$
    \end{proposition}

\begin{proof}
    Fix an ordering of $V(G)$ to break ties.
    Given an independent $m$-set $I$, start with $F=\varnothing$ and $H=V(G)$.
    While $H\ne\varnothing$ and $\Delta(G[H])>\rho p|H|$, take the first vertex $v$ of maximum degree in $G[H]$.
    If $v\in I$, add $v$ to $F$ and remove $v$ and its neighbours from $H$.
    Otherwise remove only $v$.

    Independence ensures that $I\setminus F\subseteq H$ throughout, and no edge joins $F$ to $H$.
    Each vertex tested by the algorithm belongs to $I$ precisely when it belongs to the final fingerprint $F$.
    Thus running the algorithm with $F$ in place of $I$ produces the same sequence of deletions.
    Writing $H(F)$ for the final remainder, we have
    $$
        I_m(G)\le\sum_F\binom{|H(F)|}{m-|F|},
    $$
    where the sum is over the distinct fingerprints.

    Put $g=|F|$ and $h=|H(F)|$.
    Each addition to $F$ removes at least a $\rho p$ fraction of the current set.
    If $g>0$, just before the last addition we have $1\le n(1-\rho p)^{g-1}$.
    Hence $g\le 1+(\rho p)^{-1}\log n$.
    For $K_0$ sufficiently large in terms of $\rho$, this gives $g\le m/2$ since $m\ge K_0p^{-1}\log n$.
    In particular, $h\ge m-g>0$.
    Every vertex of $H(F)$ has at most $\rho ph<ph/2$ neighbours in $H(F)$, so \textup{(i)} gives $h\le P^2/h$ and hence $h\le P$.

    Group the fingerprints by $g$ and the least integer $z\ge z_0$ such that $h\ge Pe^{-z}$.
    If $z>z_0$, then $h<Pe^{1-z}$.
    Since $z_0\ge1$, in both cases
    $$
        Pe^{-z}\le h\le Pe^{-(z-z_0)}.
    $$

    Fix $g,z$ and take $\mathcal C_z$ as in \textup{(ii)} when $Pe^{az}<n$.
    Otherwise take $\mathcal C_z=\{V(G)\}$, which also has the required properties since $a\ge1$.
    Assign each fingerprint $F$ in this group to one $C\in\mathcal C_z$ with $|S_F|\ge Pe^{-az}$, where $S_F=H(F)\cap C$.
    Let $\mathcal F_C$ consist of the fingerprints assigned to $C$.

    Fix $C$ with $\mathcal F_C\ne\varnothing$.
    Draw $b=\lceil4p^{-1}\log n\rceil$ vertices independently and uniformly from $C$ with replacement, and let $R$ be the set of vertices with no neighbour among the draws.
    For a fixed $F\in\mathcal F_C$, let $E_F$ be the event that all draws lie in $S_F$.
    Then
    $$
        \Prb(E_F)=\left(\frac{|S_F|}{|C|}\right)^b\ge e^{-2azb}.
    $$
    \par\Needspace{5\baselineskip}
    On $E_F$ we have $F\subseteq R$, since no edge joins $F$ to $S_F$.
    Conditional on $E_F$, the draws are independent and uniform on $S_F$.
    By \textup{(i)}, at most $P^2/|S_F|\le Pe^{az}$ vertices have fewer than $p|S_F|/2$ neighbours in $S_F$.
    Thus if $|R|>Pe^{az}$, some vertex with at least $p|S_F|/2$ neighbours in $S_F$ survived every draw.
    The union bound gives
    $$
        \Prb(|R|>Pe^{az}\mid E_F)
        \le\sum_{v:\,d_{S_F}(v)\ge p|S_F|/2}
           \left(1-\frac{d_{S_F}(v)}{|S_F|}\right)^b
        \le n(1-p/2)^b\le\frac1n.
    $$

    We now return to the original sample from $C$.
    For every outcome, the fingerprints $F\in\mathcal F_C$ contained in $R$ are distinct $g$-subsets of the same set $R$.
    Hence
    \begin{align*}
        \tfrac12 e^{-2azb}|\mathcal F_C|
        &\le \sum_{F\in\mathcal F_C}\Prb(E_F,\ |R|\le Pe^{az})\\
        &\le \E\left[\one_{\{|R|\le Pe^{az}\}}\binom{|R|}{g}\right]
        \le \frac{(Pe^{az})^g}{g!}.
    \end{align*}

    For a fixed fingerprint there are at most $h^{m-g}/(m-g)!$ choices for $I\setminus F$.
    Thus the number of independent sets with parameters $g,z$ is at most
    $$
        2|\mathcal C_z|e^{2azb}\frac{(Pe^{az})^g}{g!}
        \frac{(Pe^{-(z-z_0)})^{m-g}}{(m-g)!}
        =\frac{P^m}{m!}\binom mg
        \cdot 2|\mathcal C_z|e^{az(2b+g)}e^{-(m-g)(z-z_0)}.
    $$
    Since $|\mathcal C_z|\le n^{az/p}$ and $b,g=O_\rho(p^{-1}\log n)$, we may take $K_0=K_0(\rho,a)\ge4$ large enough that
    $$
         2|\mathcal C_z|e^{az(2b+g)}\le n^{K_0z/(4p)}.
    $$
    For fixed $g$, the geometric series in $z\ge z_0$ has first term $n^{K_0z_0/(4p)}$ and ratio $n^{K_0/(4p)}e^{-(m-g)}\le n^{-K_0/(4p)}\le\tfrac12$, since $m-g\ge m/2\ge K_0(\log n)/(2p)$.
    Summing first over $z$ and then over $g$ gives
    \begin{equation*}
        I_m(G)\le\frac{2P^m}{m!}\,n^{K_0z_0/(4p)}\sum_{0\le g\le m/2}\binom mg
        \le\frac{2^{m+1}P^m}{m!}\,n^{K_0z_0/p}.\qedhere
    \end{equation*}
\end{proof}

\begin{proof}[Proof of Theorem~\ref{thm:count}]
    Put $p=q/n$, $P=4c\sqrt q/p$ and $z_0=\lceil\log\log q\rceil$.
    For large $q$ we have $1\le P\le n$ and $z_0\ge1$.
    Equation~\eqref{eq:low} gives condition~\textup{(i)} of Proposition~\ref{prop:counting}, and Lemma~\ref{lem:family} gives~\textup{(ii)} with $\rho=10^{-4}$ and $a=202$.

    Let $K_0$ be the corresponding constant and take $m=\lceil Kp^{-1}\log q\rceil$, where $K\ge K_0/\varepsilon$ is fixed.
    Since $\log q\ge\varepsilon\log n$, we have $m\ge K_0p^{-1}\log n$ and $m=o(n)$.
    Assuming $I_m(G)>0$, Proposition~\ref{prop:counting}, $m!\ge(m/e)^m$ and $\binom nm\ge(n/m)^m$ give
    $$
        \log\frac{I_m(G)}{\sqrt{\binom nm}}
        \le K_0z_0p^{-1}\log n+\frac{m}{2}\log\frac{P^2}{nm}+O(m).
    $$
    Now
    $$
        K_0z_0p^{-1}\log n\le\frac{K_0}{\varepsilon K}mz_0,\qquad
        \frac{P^2}{nm}=\frac{16c^2}{pm}\le\frac{16c^2}{K\log q}.
    $$
    As $z_0=\log\log q+O(1)$, we obtain
    $$
        \log\frac{I_m(G)}{\sqrt{\binom nm}}
        \le\left(\frac{K_0}{\varepsilon K}-\frac12\right)m\log\log q+O(m).
    $$
    Choosing $K>K_0/(\varepsilon(1/2-\beta))$ gives the desired bound for all sufficiently large $n$.
\end{proof}

\goodbreak
\begin{samepage}
    \noindent\emph{Remark.}
    The estimate in Theorem~\ref{thm:count} cannot be extended to any $\beta>1/2$, even for $C_4$-free graphs.
    In the polarity graph of Section~\ref{sec:polarity} with $\ell=2$, delete all edges inside a set $U$ of $u=\lfloor n/(2\sqrt q)\rfloor$ vertices to obtain $G'$.
    Put $p=q/n$.
    Restricting $A-pJ$ to the rows and columns indexed by $U$ gives $\|A[U]-pJ[U]\|\le\|A-pJ\|$, so $\|A[U]\|\le\|A-pJ\|+pu$.
    Thus, by the formula for $f_2$, the adjacency matrix $A'$ of $G'$ satisfies $\|A'-pJ\|\le\|A-pJ\|+\|A[U]\|\le 2(\sqrt q+1)+pu\le3\sqrt q$ for large $q$.
    For any fixed $K>0$, we have $m=\lceil K(n/q)\log q\rceil=o(u)$, so
    $$
        \frac{I_m(G')}{\sqrt{\binom nm}}\ge\frac{\binom um}{\sqrt{\binom nm}}
        \ge\left(\frac{u}{\sqrt{enm}}\right)^m
        =\exp\bigl(-\tfrac12m\log\log q+O_K(m)\bigr).
    $$

\end{samepage}

\section*{Acknowledgements}
The author thanks Hong Liu for suggesting that the three-colour Ramsey problem for even cycles be studied in its own right.

The author used OpenAI's ChatGPT (GPT-6.3 Astra) to develop proof strategies and derive estimates.
ChatGPT also assisted with drafting, checking and revising the manuscript.
The author has independently verified all the proofs and takes full responsibility for the paper's content and correctness.

\end{document}